\documentclass[reqno,11pt]{amsart}

\usepackage{amssymb}
\usepackage{amsmath}
\usepackage{amsthm}
\usepackage{newlfont}
\usepackage{enumerate}
\usepackage{xcolor}

\theoremstyle{plain}
\newtheorem{theorem}{Theorem}[section]
\newtheorem{corollary}[theorem]{Corollary}
\newtheorem{lemma}[theorem]{Lemma}
\newtheorem{proposition}[theorem]{Proposition}

\theoremstyle{definition}
\newtheorem{definition}[theorem]{Definition}
\newtheorem{example}[theorem]{Example}

\theoremstyle{remark}
\newtheorem*{remark}{Remark}
\newtheorem*{remarks}{Remarks}

\newcommand{\CC}{\mathbb{C}}
\newcommand{\DD}{\mathbb{D}}
\newcommand{\RR}{\mathbb{R}}
\renewcommand{\hat}{\widehat}
\renewcommand{\tilde}{\widetilde}
\renewcommand{\Re}{\operatorname{Re}}

\begin{document}

\title[Analytic multifunctions]{Analytic multifunctions in non-autonomous complex dynamics}

\author[L. Baribeau]{Line Baribeau}
\address{D\'epartement de math\'ematiques et de statistique, Universit\'e Laval, 1045 avenue de la M\'edecine, Qu\'ebec (QC), G1V 0A6, Canada}
\email{lbarib@mat.ulaval.ca}

\author[J. Fortier]{J\'er\^ome Fortier}
\address{Department of Mathematics and Statistics, McGill University, 805 Sherbrooke Street West, Montr\'eal (QC), H3A 0B9, Canada}
\email{jerome.fortier@mcgill.ca}

\author[T. Ransford]{Thomas Ransford}
\address{D\'epartement de math\'ematiques et de statistique, Universit\'e Laval, 1045 avenue de la M\'edecine, Qu\'ebec (QC), G1V 0A6, Canada}
\email{ransford@mat.ulaval.ca}

\dedicatory{In memory of Bernard Aupetit}

\begin{abstract}
We extend a classical theorem on the analytic variation of Julia sets to non-autonomous polynomial iteration. For a holomorphic family satisfying natural uniformity assumptions, the Julia set varies lower semicontinuously and its upper semicontinuous regularization is an analytic multifunction. This regularization agrees with the Julia set on a dense $G_\delta$-subset of the parameter domain, and its boundary is contained in the Julia set except for a 
parameter set of logarithmic capacity zero. We  give examples to show that this exceptional set may be non-empty, and that the hypotheses of our theorems are sharp. Our proofs replace the characterization of Julia sets in terms of repelling periodic points by tools from potential theory.
\end{abstract}

\thanks{Ransford's research was supported  by NSERC Discovery Grant RGPIN-2026-04565}

\keywords{Non-autonomous system, Julia set, analytic multifunction}

\makeatletter
\@namedef{subjclassname@2020}{\textup{2020} Mathematics Subject Classification}
\makeatother

\subjclass[2020]{Primary 37F10, Secondary 37F44}

\date{15 Dec 2026}

\maketitle

%%%%%%%%%%%%%%%%%%%%%%%%%%%%%%

\section{Introduction}\label{S:intro}

\subsection{Background}
The Julia set of a rational map is the set of points at which iteration exhibits unstable behaviour.
A famous family of examples, 
whose fractal geometry was popularized by Mandelbrot \cite{Ma82}, 
consists of the Julia sets
$J(\lambda)$ associated with the quadratic polynomials $P_\lambda(z)=z^2+\lambda$.
Their topology  depends on the position of the parameter $\lambda$  relative to the Mandelbrot set $M$. 

It is known that, on each connected component
of the interior of  $M$,  
the multifunction 
$\lambda\mapsto J(\lambda)$ varies as
a holomorphic motion. The same is true locally on the exterior of $M$.
On the boundary $\partial M$, however, the multifunction $J(\lambda)$ may be discontinuous. 
Nevertheless, $J(\lambda)$  is lower semicontinuous on the whole of $\CC$, and its
upper semicontinuous regularization $J^*(\lambda)$ is an
analytic multifunction there. The notion of analytic multifunction, 
which is weaker than that of holomorphic motion, will be explained in \S\ref{S:amfs} below.

These analyticity results for the family $z^2+\lambda$ are consequences 
of theorems about more general analytic families of rational maps. 
The theorem for holomorphic motions is due to Ma\~n\'e, Sad and Sullivan \cite{MSS83}, and that
for analytic multifunctions is a result of Baribeau and Ransford \cite{BR92}.

For non-autonomous systems of polynomials
(namely compositions of polynomials that may change at each step),
analogues of the Ma\~n\'e--Sad--Sullivan result were 
established by Comerford \cite{Co08} and by 
Mayer, Skorulski and Urba\'nski \cite{MSU13}.
Our aim here is to extend the result of Baribeau--Ransford to this  same setting.
The challenge arises from the fact that 
the Julia set is no longer the closure of the repelling periodic points. 
We therefore  use a different approach, based on potential theory.

%%%%%%%%%%%%%%%%%%%%%%%%%%%%%%%%

\subsection{New results}

Let $\{P_n\}_{n\ge1}$ be a sequence of polynomials.
We  set $Q_n:=P_n\circ\dots\circ P_1$.
The associated {\em Fatou set} $F$ is the set  of points $z\in\CC$
 such that $(Q_n)_{n\ge1}$
is a normal family on some neighbourhood of $z$,
and the corresponding \emph{Julia set} $J$ is the complement
$\CC\setminus F$.

Let $\Lambda$ be a domain (connected open set) in $\CC$. We
call a collection of polynomials 
$\{P_{n,\lambda}\}_{n\ge1,\lambda\in\Lambda}$
an \emph{analytic family} if, for each $n\ge1$,
the map $(\lambda,z)\mapsto P_{n,\lambda}(z)$
is holomorphic on $\Lambda\times\CC$.
This is equivalent to asserting that each coefficient of $P_{n,\lambda}$ 
is a holomorphic function of $\lambda$.

Our goal is to study the variation of the Julia set $J(\lambda)$
of the system $\{P_{n,\lambda}\}$. 
To state our results, it is helpful to
introduce a little more notation.
Given a polynomial $P$ of degree $d$, say $P(z)=\sum_{j=0}^d a_jz^j$, we write
\begin{equation}\label{E:normfloordef}
\|P\|:=\sum_{j=0}^d|a_j|
\qquad\text{and}\qquad
\lfloor P\rfloor:=|a_d|.
\end{equation}

Our first result concerns lower semicontinuity of $J$.
To say that $J$ is lower semicontinuous on $\Lambda$ means that
for each $V$ open in $\CC$, the set of $\lambda$ for which
$J(\lambda)\cap V\ne\emptyset$ is open in $\Lambda$.

\begin{theorem}\label{T:lsc}
Let $\{P_{n,\lambda}\}_{n\ge1,\lambda\in\Lambda}$
be an analytic family of polynomials, and let $J(\lambda)_{\lambda\in\Lambda}$
be the associated family of Julia sets. Suppose, in addition, that
\begin{equation}\label{E:unif}
\min_{n,\lambda}\deg P_{n,\lambda}\ge2,
\qquad
\inf_{n,\lambda}\lfloor P_{n,\lambda}\rfloor>0
\qquad\text{and}\qquad
\sup_{n,\lambda}\frac{\|P_{n,\lambda}\|}{\lfloor P_{n,\lambda}\rfloor}<\infty.
\end{equation}
Then the multifunction $\lambda\mapsto J(\lambda)$ is  lower semicontinuous  on $\Lambda$.
\end{theorem}

\begin{remarks}
(i) In the classical (autonomous) setting, 
Theorem~\ref{T:lsc} is an easy consequence of the fact that the Julia
set  of a single polynomial of degree $d\ge2$ 
can be characterized as the
closure of the set of repelling periodic points. 
No such characterization holds in the non-autonomous setting, 
so, to prove Theorem~\ref{T:lsc},  different ideas are needed.

(ii) In \S\ref{S:examples}, we shall give examples to show that
Theorem~\ref{T:lsc} breaks down if any one of the conditions in 
\eqref{E:unif} is omitted.  Note, however, that we do not need to
assume any upper bounds on the degrees 
$\deg P_{n,\lambda}$ or on the moduli $\lfloor P_{n,\lambda}\rfloor$
of the leading coefficients.
\end{remarks}

To say that $J$ is upper semicontinuous on $\Lambda$ means that,
for each $U$ open in $\CC$, the set of $\lambda$ for which
$J(\lambda)\subset U$ is open in $\Lambda$. However, in general, this is not the case, 
even in the classical autonomous setting. 
We define the \emph{upper semicontinuous regularization} $J^*$ of $J$
by putting
\[
J^*(\lambda):=\bigcap_{r>0}\overline{\Bigl(\bigcup_{|\mu-\lambda|<r}J(\mu)\Bigr)} \quad(\lambda\in\Lambda).
\]
Under the hypotheses \eqref{E:unif},
$J$ is uniformly bounded, and
 $J^*$ is the smallest upper semicontinuous, compact-valued multifunction
containing $J$. The difference between the sets $J^*(\lambda)$
and $J(\lambda)$ measures the discontinuity of $J$ at~$\lambda$.

Our second result concerns the analyticity of $J^*$,
and compares $J^*$ with~$J$.
Analytic multifunctions will be defined and their properties described in \S\ref{S:amfs}.

\begin{theorem}\label{T:anal}
Let $\{P_{n,\lambda}\}_{n\ge1,\lambda\in\Lambda}$
be an analytic family of polynomials satisfying \eqref{E:unif}.
Let $J(\lambda)_{\lambda\in\Lambda}$ be the associated family of Julia sets,
 and  let $J^*$  be the upper semicontinuous regularization of 
 the multifunction $J$. Then 
 \begin{enumerate}[\normalfont(a)]
 \item\label{I:i} $J^*$ is an analytic multifunction on $\Lambda$;
 \item\label{I:ii} $\partial J^*(\lambda)\subset J(\lambda)$ for all $\lambda\in\Lambda$ 
 outside a set of logarithmic capacity zero;
 \item\label{I:iii} $J^*(\lambda)=J(\lambda)$ for all $\lambda$ in a dense $G_\delta$-subset of $\Lambda$.
 \end{enumerate}
 \end{theorem}

\begin{remarks}
(i) In the autonomous setting, Theorem~\ref{T:anal} reduces to
(the polynomial case of) a result of Baribeau--Ransford \cite[Theorem~2.2]{BR92}. 
The proof of their result, 
being based on the description of the Julia set in terms of repelling periodic points, 
no longer applies in
the non-autonomous setting. To establish Theorem~\ref{T:anal},
we shall need to use a different characterization of the Julia set, 
whose use requires further tools from potential theory.

(ii) In \S\ref{S:examples}, we shall give examples to show that
Theorem~\ref{T:anal} breaks down if any one of the conditions in 
\eqref{E:unif} is omitted.  Once again, no upper bounds on the degrees  $\deg P_{n,\lambda}$ or on the
moduli $\lfloor P_{n,\lambda}\rfloor$ of the leading
coefficients are needed.

(iii) It is reasonable to ask whether the exceptional set of capacity zero
in Theorem~\ref{T:anal}\,\eqref{I:ii} can ever be non-empty.
In the autonomous case studied in \cite[Theorem~2.2]{BR92}, 
it turns out that the exceptional set is always empty.
This was proved by Wu \cite{Wu95} via a case-by-case study
of different types of Fatou components. Wu's argument no longer applies in the non-autonomous
case, and  in this setting the exceptional set can
indeed  be non-empty. We shall
present an example in \S\ref{S:examples}.
\end{remarks}

The rest of this article is organized as follows.
We describe the necessary background 
on non-autonomous systems of polynomials
in \S\ref{S:nonauto},  and on analytic multifunctions
in \S\ref{S:amfs}.
Theorems~\ref{T:lsc}  and \ref{T:anal}
are established 
in  \S\ref{S:pflsc} and  \S\ref{S:pfanal} respectively.
Finally, in \S\ref{S:examples}, we present a number of examples
to illustrate the sharpness of our  results.

%%%%%%%%%%%%%%%%%%%%%%%%%%%%%%%%%%%%

\section{Background on non-autonomous systems of polynomials}\label{S:nonauto}

In this section we review some basic material
concerning Julia sets of  non-autonomous systems of polynomials.
For the background, we refer to the articles of  B\"uger \cite{Bu97} and Comerford \cite{Co04}. 
Both articles use the terminology `random iteration'; 
the more recent literature generally uses the term `non-autonomous systems' 
to avoid possible confusion with probabilistic dynamics.

We consider the set-up already described in the introduction.
Let $\{P_n\}_{n\ge1}$ be a sequence of polynomials.
We  write $Q_n:=P_n\circ\dots\circ P_1$.
The {\em Fatou set} and the {\em attracting basin of $\infty$} of $\{P_n\}_{n\ge1}$ are defined 
respectively by
\begin{align*}
F&:=\{z\in\CC: \{Q_n\}_{n\ge1} \text{ is  a 
normal family on some neighbourhood of } z\},\\
A_\infty&:=\{z\in\CC: Q_n\to\infty\text{~uniformly in a neighbourhood of~} z\}.
\end{align*}
We shall work mainly with their respective complements, the {\em Julia set}
$J:=\CC\setminus F$  and
$K:=\CC\setminus A_\infty$.

\begin{lemma}\label{L:escapeR}
Let $P(z)=\sum_{j=0}^d a_jz^j$ be a polynomial of degree $d$,
 let $\|P\|$ and $\lfloor P\rfloor$ be defined as in \eqref{E:normfloordef},
 and let 
\[
R\ge 1+(2+\|P\|)/\lfloor P\rfloor.
\]
Then 
\begin{equation}\label{E:escapeR1}
|P(z)|\ge (2/R)|z|^d\quad (|z|\ge R).
\end{equation}
If, in addition, $d\ge2$, then 
\begin{equation}\label{E:escapeR2}
|P(z)|\ge 2|z|\quad(|z|\ge R).
\end{equation}
\end{lemma}

\begin{proof}
If $|z|\ge R$, then, by the triangle inequality,
\[
|P(z)|
\ge 
\lfloor P\rfloor|z|^{d}-\|P\||z|^{d-1}
\ge \bigl(\lfloor P\rfloor-\|P\|/R \bigr)|z|^{d}
\ge (2/R)|z|^{d}.
\]
This proves \eqref{E:escapeR1}.
If also $d\ge2$, then $(2/R)|z|^d\ge  2|z|$,
which gives \eqref{E:escapeR2}.
\end{proof}

To avoid pathologies, it is customary to make certain assumptions about the polynomials $P_n$.
In the rest of this section, we shall assume that
\begin{equation}\label{E:hyp1}
\min_{n\ge1}\deg P_n\ge 2,
\qquad
\inf_{n\ge1}\lfloor P_n\rfloor>0
\qquad\text{and}\qquad
\sup_{n\ge1}\|P_n\|/\lfloor P_n\rfloor<\infty.
\end{equation}
Lemma~\ref{L:escapeR}  then implies that, if we fix
$R\ge 1+\sup_n(2+\|P_n\|)/\lfloor P_n\rfloor$,
then $|P_n(z)|\ge 2|z|$ for all $n$ and all $|z|\ge R$. Thus, if ever $|Q_m(z)|> R$,
then $|Q_n(z)|> 2^{n-m}R$ for all $n\ge m$. 
Therefore $z\in A_\infty$ if and only if $|Q_n(z)|> R$ for some~$n$.
The number $R$ is sometimes called an {\em escape radius}.  

The following result summarizes some standard properties of $J$ and $K$.
The proofs are fairly elementary consequences of the existence of an escape radius, and can be
found, for example, in \cite{Bu97,Co04}.

\begin{proposition}\label{P:general}
Let $\{P_n\}_{n\ge1}$ be a sequence of polynomials satisfying \eqref{E:hyp1}. Then:
\begin{enumerate}[\normalfont(a)]
\item\label{I:gen1} $J,K$ are non-empty compact subsets of $\CC$;
\item\label{I:gen2} $J=\partial K$ and $K=\widehat{J}$ (the polynomial hull of $J$);
\item\label{I:gen3} $Q_n^{-1}(Q_n(J))=J$ and $Q_n^{-1}(Q_n(K))=K$ for all $n\ge1$.
\end{enumerate}
\end{proposition}

Note that \eqref{I:gen2} implies that $J=\partial A_\infty$.
It also shows that $K$ is obtained from $J$
by filling in its holes. For this reason, $K$ is sometimes called the {\em filled-in Julia set}.
Part~\eqref{I:gen3} is a property analogous to the complete invariance 
of $J$ and~$K$ in the classical setting.

As mentioned in the introduction, the characterization
of the Julia set as the closure of the repelling periodic 
points is no longer available in the non-autonomous setting.
Instead, we shall use the following characterizations 
of $J$ and  $K$. We write $\overline{B}(0,R):=\{z:|z|\le R\}$.

\begin{theorem}\label{T:charKJ}
Let $\{P_n\}_{n\ge1}$ be a sequence of polynomials satisfying \eqref{E:hyp1}, 
and set $Q_n:=P_n\circ\cdots\circ P_1$.
Let $R\ge 1+\sup_n(2+\|P_n\|)/\lfloor P_n\rfloor$.
Then
\begin{equation}\label{E:charK}
K=\bigcap_{n\ge1}Q_n^{-1}(\overline{B}(0,R)),
\end{equation}
and,  for any pair of distinct points  $a,b$ with $|a|,|b|\ge R$, 
\begin{equation}\label{E:charJ}
J=\bigcap_{n\ge1}\Bigl(\overline{\bigcup_{k\ge n}Q_k^{-1}\{a,b\}}\Bigr).
\end{equation}
\end{theorem}
 
\begin{proof}
Taking complements, 
we see that \eqref{E:charK} is simply an expression of the fact that
$z\in A_\infty$ iff there exists $n$ such that $|Q_n(z)|> R$.

We now turn to \eqref{E:charJ}.
Let us denote by $I$ the right-hand side of \eqref{E:charJ}. 
We first show that $I\subset J$.
Since $|a|,|b|\ge R$,
we have $Q_k^{-1}\{a,b\}\subset A_\infty$
for all $k$, so $I\subset \overline{A}_\infty$.
Moreover, $I\cap A_\infty=\emptyset$, because if $z\in I \cap A_\infty$ and $D$ is an open disk 
containing $z$ with compact closure in $A_\infty$, then $Q_k(D)\cap\{a,b\}\ne\emptyset$ for infinitely many $k$, which contradicts the fact that $Q_{k}\to\infty$ uniformly on $D$. It follows that $I\subset\overline{A}_\infty\setminus A_\infty=J$.

Now we show that $J\subset I$.
If $z\notin I$, then there exists $n\ge1$ and
a neighbourhood $W$ of $z$ such that $Q_k(W)\cap\{a,b\}=\emptyset$ for all $k\ge n$.
By Montel's theorem, it follows that $\{Q_k\}_{k\ge1}$ is a normal family on $W$,
and thus $z\notin J$. This completes the proof of the theorem. 
\end{proof}

As an application of Theorem~\ref{T:charKJ}, we
derive a formula for the logarithmic capacity $c(J)$
of $J$,
which will play a useful role in the proofs of
Theorems~\ref{T:lsc} and \ref{T:anal}.
For background on  capacity,
we refer to \cite[Chapter~5]{Ra95}.

\begin{corollary}\label{C:capJ}
Let $\{P_n\}_{n\ge1}$ be a sequence of polynomials
satisfying \eqref{E:hyp1}. Then the logarithmic
capacity of the Julia set is given by
\begin{equation}\label{E:capJ}
c(J)=\exp\Bigl(-\sum_{n\ge1}\frac{\log\lfloor P_n\rfloor}{D_n}\Bigr),
\end{equation}
where $D_n:=\prod_{k=1}^n\deg(P_k)$.
By convention, $\exp(-\infty)=0$.
\end{corollary}

\begin{proof}
As $\hat{J}=K$, we have $c(J)=c(K)$,
so it is enough to compute $c(K)$.
With $Q_n$ and $R$ as in Theorem~\ref{T:charKJ},
we have $K=\cap_{n\ge1}Q_n^{-1}(\overline{B}(0,R))$.
The sequence $Q_n^{-1}(\overline{B}(0,R))$
is decreasing, so
\[
c(K)=\lim_{n\to\infty}c(Q_n^{-1}(\overline{B}(0,R)))
=\lim_{n\to\infty}\Bigl(\frac{R}{\lfloor Q_n\rfloor}\Bigr)^{1/\deg Q_n}.
\]
Now $\lfloor Q_n\rfloor^{1/\deg Q_n}=
\prod_{k=1}^n\lfloor P_k\rfloor^{1/\deg Q_k}$
and $\deg Q_n=\prod_{k=1}^n\deg P_k=D_n$. Hence
\[
\Bigl(\frac{R}{\lfloor Q_n\rfloor}\Bigr)^{1/\deg Q_n}
=\exp\Bigl(\frac{\log R}{D_n}-\sum_{k=1}^n\frac{\log\lfloor P_k\rfloor}{D_k}\Bigr).
\]
Let $n\to\infty$
and note that $|(\log R)/D_n|\le |\log R|/2^n\to0$.
\end{proof}

%%%%%%%%%%%%%%%%%%%%%%%%%%%%%%%

\section{Background on analytic multifunctions}\label{S:amfs}

In this section we define  the notion of analytic
multifunction that appears in
Theorem~\ref{T:anal}. The definition of analytic multifunction that we use below was
introduced by S\l odkowski \cite[Definition~4.1]{Sl81} in his work on the variation
of spectra of holomorphic operator-valued functions.
The article of Aupetit \cite{Au94} provides a useful
survey of analytic multifunctions and their properties.

In what follows, we write $\kappa(\CC)$ to denote the family of 
non-empty compact subsets of $\CC$. 
Let $\Lambda$ be a domain in
$\CC$ and let  $H:\Lambda\to\kappa(\CC)$ 
be a multifunction.
Recall that $H$ is \emph{upper semicontinuous} if, for each $U$  open in $\CC$,
the set $\{\lambda\in\Lambda: H(\lambda)\subset U\}$ is open in $\Lambda$,
and \emph{lower semicontinuous} if, for each $V$ open 
 in $\CC$, the set $\{\lambda\in\Lambda: H(\lambda)\cap V\ne\emptyset\}$ is open in $\Lambda$.
 It is \emph{continuous} if it is both upper and lower
 semicontinuous.
The \emph{graph} of $H$ is the set $\{(\lambda,z)\in\Lambda\times\CC:z\in H(\lambda)\}$.
It is automatically closed in $\Lambda\times \CC$ if $H$ is upper semicontinuous.

There are a number of equivalent ways of defining analytic multifunctions.
We shall adopt an approach using subharmonic  functions.
For background on subharmonic and plurisubharmonic functions, 
see for example \cite{Ra95} and \cite{Kl91} respectively.

\begin{definition}\label{D:amfdef}
Let $\Lambda$ be a domain in  $\CC$.
A multifunction $H:\Lambda\to\kappa(\CC)$ is called \emph{analytic} 
if it is upper semicontinuous and if,
for each open subset $\Omega$ of $\Lambda$
and each plurisubharmonic function $v$ defined
on an open neighbourhood  of the graph of $H|_\Omega$,
the function
\begin{equation}\label{E:amfdef}
u(\lambda):=\sup\bigl\{v(\lambda,z):z\in H(\lambda)\bigr\} 
\end{equation}
is subharmonic on $\Omega$.
\end{definition}

The following theorem furnishes some basic
examples of analytic multifunctions.

\begin{theorem}\label{T:amfexs}
Let $\Lambda$ be a domain in $\CC$.
\begin{enumerate}[\normalfont(a)]
\item\label{I:const}
If $H:\Lambda\to\kappa(\CC)$ is constant, then it is an analytic
multifunction.
\item\label{I:holo} Let $f:\Lambda\to\CC$ be a function, and set
$H(\lambda):=\{f(\lambda)\}$. Then $H$ is an analytic
multifunction if and only if $f$ is holomorphic on $\Lambda$.
\item\label{I:subh} Let $r:\Lambda\to[0,\infty)$ be a function,
and set $H(\lambda):=\overline{B}(0,r(\lambda))$.
Then $H$ is an analytic multifunction if and only if
$\log r$ is subharmonic on~$\Lambda$.
\end{enumerate}
\end{theorem}

\begin{proof}
See \cite[Proposition~1.1]{Ra86}.
\end{proof}

The next result lists various ways of constructing
new analytic multifunctions from old.

\begin{proposition}\label{P:amfconstructions}
Let $\Lambda$ be a domain in $\CC$.
\begin{enumerate}[\normalfont(a)]
\item\label{I:intersection} Let $(H_n)_{n\ge1}$ be a sequence  of analytic multifunctions 
on $\Lambda$ such that 
$H_1(\lambda)\supset H_2(\lambda)\supset H_3(\lambda)\supset\cdots$
 for each $\lambda\in\Lambda$.
If $H(\lambda):=\cap_{n\ge1}H_n(\lambda)$,
then $H$ is analytic on $\Lambda$.
\item\label{I:union} Let $(H_\alpha)_{\alpha\in A}$ be analytic multifunctions on $\Lambda$ and, for each $\lambda\in\Lambda$,
set  $H(\lambda):=\cup_{\alpha\in A}H_\alpha(\lambda)$.
If $H$
is compact-valued and upper semicontinuous, then $H$ is analytic
on $\Lambda$.
\item\label{I:polyhull}
Let $H$ be an analytic multifunction on $\Lambda$
and, for each $\lambda\in\Lambda$, let $\hat{H}(\lambda)$
be the polynomial hull of $H(\lambda)$. Then $\hat{H}$
is analytic on $\Lambda$.
\item\label{I:implicit}
Let $H$ be an analytic multifunction on $\Lambda$
and let $f:\Lambda\times\CC\to\CC$ be holomorphic.
For $\lambda\in\Lambda$, 
define $\tilde{H}(\lambda):=\{z\in\CC:f(\lambda,z)\in H(\lambda)\}$.
If $\tilde{H}$ takes non-empty compact values and is locally bounded,
then it is analytic on $\Lambda$.
\end{enumerate}
\end{proposition}

\begin{proof}
Parts~\eqref{I:intersection} and \eqref{I:union} are 
easy consequences of the analogous properties 
for subharmonic functions.
Part~\eqref{I:polyhull} is proved in \cite[Theorem~7.1.2]{Au91},
and part~\eqref{I:implicit} is a special case of 
\cite[Corollary~4.2]{Ra84}.
\end{proof}

We shall need a generalization of 
Proposition~\ref{P:amfconstructions}\,\eqref{I:union}
that will play an important role in the proof of Theorem~\ref{T:anal}.
Let $\Lambda$ be a domain in $\CC$ and let 
$H:\Lambda\to\kappa(\CC)$ be a locally bounded multifunction.
Its \emph{upper semicontinuous regularization} $H^*:\Lambda\to\kappa(\CC)$ is defined by
\[
H^*(\lambda):=\bigcap_{r>0}\overline{\Big(\bigcup_{|\lambda-\mu|<r}H(\mu)\Bigr)}
\quad(\lambda\in\Lambda).
\]
It is the smallest upper semicontinuous multifunction containing $H$.

\begin{theorem}\label{T:uscreg}
Let $\Lambda$ be a domain in $\CC$ and, for $n\ge1$,
let $H_n:\Lambda\to\kappa(\CC)$ be analytic multifunctions.
Define 
\[
H(\lambda):=\overline{\bigcup_{n\ge1}H_n(\lambda)}
\quad(\lambda\in\Lambda),
\]
and suppose that $H$ is locally bounded on $\Lambda$. Then:
\begin{enumerate}[\normalfont(a)]
\item\label{I:uscreg1} $H^*$ is an analytic multifunction on $\Lambda$;
\item\label{I:uscreg2} $\partial H^*(\lambda)\subset H(\lambda)$
for all $\lambda\in\Lambda$ outside a Borel set of capacity zero.
\end{enumerate}
\end{theorem}

\begin{proof}
See  \cite[Theorem~1.6]{BR92}.
\end{proof}

Combining Theorem~\ref{T:amfexs}\,\eqref{I:holo}
and Proposition~\ref{P:amfconstructions}\,\eqref{I:union},
we see that an upper semicontinuous 
multifunction $H:\Lambda\to\kappa(\CC)$ is analytic
whenever its graph is a union
of graphs of holomorphic functions.
Thus the notion of analytic multifunction 
includes that of holomorphic motion (the latter
corresponds to the case where the graphs of
the holomorphic functions are disjoint).
For more on holomorphic motions,
we refer to the book of Astala, Iwaniec and Martin
\cite{AIM09}.

Unlike holomorphic motions,
which have very strong continuity properties,
analytic multifunctions may be discontinuous.
For instance, the example in Theorem~\ref{T:amfexs}\,\eqref{I:subh}
is discontinuous whenever $\log r$ is a discontinuous
subharmonic function. 
This lack of continuity is both an advantage and a disadvantage.
On the one hand, it allows for greater flexibility,
but on the other hand, it can make proofs more difficult.

The following result provides a sufficient condition for
continuity of analytic multifunctions. It appears as Corollary~2.1.10 in \cite{Au94},
but without proof. As it will be needed in the sequel, 
we provide a short proof here. The proof is a nice illustration
of the use of the definition of analytic multifunction.

\begin{theorem}\label{T:totdisc}
Let $\Lambda$ be a domain in $\CC$ and let 
$H:\Lambda\to\kappa(\CC)$ be an analytic multifunction.
Suppose that, for each $\lambda\in\Lambda$, the compact set
$H(\lambda)$ is  totally disconnected. Then $H$ is continuous
on $\Lambda$.
\end{theorem}

\begin{proof}
By the definition of analyticity, $H$ is upper semicontinuous, so
it suffices to prove that $H$ is lower semicontinuous.
Let $\lambda_0\in\Lambda$ and let $V$ be an open subset
of $\CC$ such that $H(\lambda_0)\cap V\ne\emptyset$.
We need to show that there exists an open neighbourhood $\Delta$
of $\lambda_0$ such that $H(\lambda)\cap V\ne\emptyset$
for all $\lambda\in \Delta$.

As $H(\lambda_0)$ is a totally disconnected compact set,
it has a base of open-and-closed sets. Therefore there
exists an open subset $W$ of $V$ such that 
$H(\lambda_0)\cap W\ne\emptyset$ and 
$H(\lambda_0)\cap\partial W=\emptyset$.
By upper semicontinuity, there exists an open disk $\Delta$
around $\lambda_0$ 
such that $H(\lambda)\cap\partial W=\emptyset$
for all $\lambda\in \Delta$. Define $v:\Delta\times(\CC\setminus\partial W)\to[0,\infty)$ by
\[
v(\lambda,z):=
\begin{cases}
1, &z\in W,\\
0, &z\in\CC\setminus\overline{W},
\end{cases}
\]
and set
\[
u(\lambda):=\sup\{v(\lambda,z):z\in H(\lambda)\} \quad(\lambda\in \Delta).
\]
By Definition~\ref{D:amfdef}, 
since $v$ is plurisubharmonic on its domain, 
 $u$ is subharmonic on $\Delta$. Clearly $u\le 1$ on $\Delta$ and $u(\lambda_0)=1$.
By the maximum principle for subharmonic functions,
it follows that $u\equiv1$ on $\Delta$. 
This means that $H(\lambda)\cap W\ne\emptyset$ for all $\lambda\in \Delta$,
and so $H(\lambda)\cap V\ne\emptyset$ for all $\lambda\in \Delta$.
\end{proof}

Despite their possible discontinuity, analytic multifunctions retain a number of analyticity properties:
a maximum principle, an open mapping theorem, an argument
principle, a Rouch\'e theorem, a Liouville theorem and a Picard theorem. 
They also exhibit good multifunction properties: a localization
theorem, weak lower semicontinuity of the boundary, and 
so-called scarcity theorems for finite- and countable-valued functions. 
The diameter and the capacity of an analytic multifunction are both log-subharmonic functions.
For more information on these properties, we refer to \cite{Au94, Ra84, Ra85, Ra86}.

We conclude this section by relating
analytic multifunctions and
non-autonomous systems of polynomials.
The following theorem is the (much simpler)
analogue of Theorem~\ref{T:anal} for filled-in Julia sets.
Analytic dependence of non-auto\-no\-mous filled-in Julia sets 
was studied by Klimek \cite{Kl03} and by Klimek and Kosek \cite{KK06}.
The formulation below also covers filled-in Julia sets of capacity zero, 
a case excluded by the hypotheses of the results cited above,
 but needed later in this article.
 
\begin{theorem}\label{T:Kanal}
Let $\Lambda$ be a domain in $\CC$,
let $\{P_{n,\lambda}\}_{n\ge1,\lambda\in\Lambda}$
be an analytic family of polynomials satisfying 
\eqref{E:unif}, 
and  let $K(\lambda)_{\lambda\in\Lambda}$
be the associated family of filled-in Julia sets.
Then $\lambda\mapsto K(\lambda)$
is an analytic multifunction on $\Lambda$.
\end{theorem}

\begin{proof}
Fix $R\ge 1+\sup_{n,\lambda}(2+\|P_{n,\lambda}\|)/\lfloor P_{n,\lambda}\rfloor$. 
By Theorem~\ref{T:charKJ}, we have
\[
K(\lambda)=\bigcap_{n\ge1}Q_{n,\lambda}^{-1}(\overline{B}(0,R)) \quad(\lambda\in\Lambda).
\]
Now, combining Theorem~\ref{T:amfexs}\,\eqref{I:const}
and Proposition~\ref{P:amfconstructions}\,\eqref{I:implicit},
we see that the multifunction
$\lambda\mapsto Q_{n,\lambda}^{-1}(\overline{B}(0,R))$ 
is analytic on $\Lambda$ for each $n$.
Also, because of the choice of $R$, the sequence
of sets  $Q_{n,\lambda}^{-1}(\overline{B}(0,R))$  
decreases with $n$. 
By Proposition~\ref{P:amfconstructions}\,\eqref{I:intersection},
it follows that $K$ is analytic on $\Lambda$.
 \end{proof}

%%%%%%%%%%%%%%%%%%%%%%%%%%%%%%%

\section{Lower semicontinuity of $J$: the proof of Theorem~\ref{T:lsc}}\label{S:pflsc}

Throughout this section, $\Lambda$ denotes a plane domain,
$\{P_{n,\lambda}\}_{n\ge1,\lambda\in\Lambda}$
is an analytic family of polynomials satisfying 
\eqref{E:unif}, 
and  $J(\lambda)_{\lambda\in\Lambda}$ and $K(\lambda)_{\lambda\in\Lambda}$
are the associated families of Julia sets and filled-in Julia sets respectively.

The proof of Theorem~\ref{T:lsc} proceeds via several lemmas.

\begin{lemma}\label{L:degrees}
For each $n\ge1$, the degree of $P_{n,\lambda}$
is independent of $\lambda$.
\end{lemma}

\begin{proof}
Fix $n\ge1$ and let $R$ be a common escape radius. 
By Lemma~\ref{L:escapeR}, 
all the zeros of $P_{n,\lambda}$ lie in $\{|z|<R\}$. 
Hence, by the argument principle,
\[
\deg(P_{n,\lambda})=\frac{1}{2\pi i}\int_{|z|=R}\frac{P_{n,\lambda}'(z)}{P_{n,\lambda}(z)}\,dz.
\]
The right-hand side is continuous and integer-valued on the connected set~$\Lambda$, 
and is therefore constant.
\end{proof}

In what follows, we write $d_n:=\deg P_{n,\lambda}$.
Thus $d_n\ge 2$ for all $n\ge1$.
Also, as before, we denote by $c(\cdot)$
the logarithmic capacity.

\begin{lemma}\label{L:capposzero}
Either $c(J(\lambda))=0$ for all $\lambda\in\Lambda$
or $c(J(\lambda))>0$ for all $\lambda\in\Lambda$.
In the latter case, $\log c(J(\lambda))$ is a harmonic
function on $\Lambda$.
\end{lemma}

\begin{proof}
By \eqref{E:unif}
we have  $\delta:=\inf_{n,\lambda}\lfloor P_{n,\lambda}\rfloor>0$.
Using Corollary~\ref{C:capJ}, we have
\[
\log c(J(\lambda))=-\sum_{n\ge1}\frac{\log(\lfloor P_{n,\lambda}\rfloor/\delta)}{D_n}-\sum_{n\ge1}\frac{\log \delta}{D_n},
\]
where $D_n=d_1\cdots d_n$.
Since $D_n\ge 2^n$, the second series certainly
converges. The summands in the first series are all
non-negative harmonic functions on the domain $\Lambda$,
since the leading coefficient is holomorphic and never
vanishes.
Hence, by Harnack's theorem, either the series diverges
for all $\lambda\in\Lambda$, or it converges
locally uniformly on $\Lambda$ to a harmonic function.
The result follows.
\end{proof}

If $c(J(\lambda))>0$, then the complement of $K(\lambda)$
has a Green's function with pole at infinity.
For each fixed parameter, 
the Green's-function construction below follows from 
Klimek's summability criterion \cite[Proposition~1]{Kl01}. 
Related convergence results for Green's functions of non-autonomous polynomial sequences, 
under different hypotheses, were obtained by Kosek and Stawiska \cite{KS25}.
We give a direct proof because it also establishes the joint continuity and pluriharmonicity that will be needed later in this article.

\begin{lemma}\label{L:green}
Suppose that $c(J(\lambda))>0$ for all $\lambda\in\Lambda$.
Then
there is a unique continuous function $g:\Lambda\times\CC\to[0,\infty)$
such that, for each $\lambda\in\Lambda$:
\begin{enumerate}[\normalfont(a)]
\item\label{I:green1} $g(\lambda,z)=0$ if and only if $z\in K(\lambda)$;
\item\label{I:green2} $g(\lambda,\cdot)$ is harmonic on $\CC\setminus J(\lambda)$;
\item\label{I:green3} $g(\lambda,z)=\log|z|+O(1)$ as $|z|\to\infty$.
\end{enumerate}
Further, $g$ is plurisubharmonic on $\Lambda\times\CC$
and pluriharmonic on the open set
$\{(\lambda,z)\in\Lambda\times\CC:g(\lambda,z)>0\}$.
\end{lemma}

\begin{proof}
The properties \eqref{I:green1}--\eqref{I:green3}
show that $g(\lambda,\cdot)$ is the Green's function of
$\CC\setminus K(\lambda)$ with pole at infinity, extended to be zero on $K(\lambda)$. 
These properties characterize $g$ uniquely.

We now turn to the existence of $g$.
As usual, we set 
$Q_{n,\lambda}:=P_{n,\lambda}\circ\cdots\circ P_{1,\lambda}$
and choose $R\ge1+\sup_{n,\lambda}(2+\|P_{n,\lambda}\|)/\lfloor P_{n,\lambda}\rfloor$.

We first establish the estimate
\begin{equation}\label{E:one-step}
0\le \log^+(|P_{n,\lambda}(w)|/R)-d_n\log^+(|w|/R)
\le \log\bigl(\lfloor P_{n,\lambda}\rfloor R^{d_n}\bigr),
\end{equation}
valid for all $n\ge1$, all $\lambda\in\Lambda$ and all $w\in\CC$.
Indeed, if $|w|\ge R$, then by Lemma~\ref{L:escapeR}
\begin{align*}
|P_{n,\lambda}(w)|\ge (2/R)|w|^{d_n}\ge R(|w|/R)^{d_n},
\end{align*}
where the last inequality uses $d_n\ge2$ and $R>1$.
This gives the lower bound in \eqref{E:one-step}
when $|w|\ge R$; when $|w|<R$, the lower bound is obvious.
For the upper bound, note that, setting $S:=\max\{|w|,R\}$,
we have
\[
|P_{n,\lambda}(w)|\le \|P_{n,\lambda}\|S^{d_n}\le
\lfloor P_{n,\lambda}\rfloor RS^{d_n}.
\]
This leads directly to the right-hand inequality in \eqref{E:one-step}.

Now, for $n\ge0$, define $g_n:\Lambda\times \CC\to[0,\infty)$
by
\[
g_n(\lambda,z):=\frac{\log^+(|Q_{n,\lambda}(z)|/R)}{D_n}
\quad(\lambda\in\Lambda,\,z\in\CC),
\]
where, as usual, $D_n=\deg Q_{n,\lambda}=d_1\cdots d_n$,
and by convention $Q_{0,\lambda}(z)=z$ and $D_0=1$.
Taking $w=Q_{n-1,\lambda}(z)$ in \eqref{E:one-step} and dividing
by $D_n$ gives
\begin{equation}\label{E:gineq}
0\le g_n(\lambda,z)-g_{n-1}(\lambda,z)\le h_n(\lambda)
\quad(n\ge 1,\,\lambda\in\Lambda,\,z\in\CC),
\end{equation}
where
\[
h_n(\lambda):=
\frac{\log\bigl(\lfloor P_{n,\lambda}\rfloor R^{d_n}\bigr)}{D_n}
\quad(n\ge1,\,\lambda\in\Lambda).
\]
Since $\lfloor P_{n,\lambda}\rfloor R\ge2$ and $R>1$, 
each $h_n$ is a positive harmonic function on $\Lambda$. Moreover, we have
\[
\sum_{n\ge1}\frac{d_n}{D_n}
=\sum_{n\ge1}\frac{1}{D_{n-1}}
\le \sum_{n\ge1}\frac{1}{2^{n-1}}=2.
\]
Using formula \eqref{E:capJ}, we deduce that
\begin{equation}\label{eq:majorant-sum}
\sum_{n\ge1}h_n(\lambda)
=\sum_{n\ge1}\Bigl(\frac{\log\lfloor P_{n,\lambda}\rfloor}{D_n}+
\frac{d_n\log R}{D_n}\Bigr)
\le-\log c(J(\lambda))+2 \log R<\infty.
\end{equation}
Harnack's theorem shows that the series on the left converges locally
uniformly in $\Lambda$. Thus, for each compact $\Sigma\subset\Lambda$,
the estimate \eqref{E:gineq} makes $(g_n)$ uniformly Cauchy on
$\Sigma\times\CC$. Its limit $g$ is therefore finite and continuous
on $\Lambda\times\CC$. Since each $g_n$ is plurisubharmonic
on $\Lambda\times\CC$, the same is true of $g$.

We next show that $g$ is pluriharmonic on the open set where it is strictly positive.
Suppose that $g(\lambda_0,z_0)>0$. Then $g_N(\lambda_0,z_0)>0$
for some $N$, and by continuity $g_N(\lambda,z)>0$
in some open neighbourhood $\Pi$ of $(\lambda_0,z_0)$. 
From the left-hand side of \eqref{E:gineq},
it follows that $g_n(\lambda,z)>0$ for all $(\lambda,z)\in\Pi$
and all $n\ge N$. Therefore 
\[
g_n(\lambda,z)=\frac{\log|Q_{n,\lambda}(z)|-\log R}{D_n}
\quad ((\lambda,z)\in\Pi,\,n\ge N).
\]
These functions are pluriharmonic on $\Pi$, since
the holomorphic functions $(\lambda,z)\mapsto Q_{n,\lambda}(z)$
do not vanish there. Their locally uniform limit $g$ is therefore pluriharmonic on $\Pi$. 
As this holds for each  pair
$(\lambda_0,z_0)$ with $g(\lambda_0,z_0)>0$, 
it follows that $g$ is pluriharmonic on $\{g>0\}$.

It remains to verify that $g$ satisfies \eqref{I:green1}--\eqref{I:green3}.

\eqref{I:green1} If $z\in K(\lambda)$, then $|Q_{n,\lambda}(z)|\le R$ for all $n$, 
so every $g_n(\lambda,z)$ is zero,
and hence $g(\lambda,z)=0$.
If $z\notin K(\lambda)$, then  $|Q_{n,\lambda}(z)|>R$ 
for some $n$, so $g_n(\lambda,z)>0$.
It follows that $g(\lambda,z)\ge g_n(\lambda,z)>0$. 
This proves \eqref{I:green1}.

\eqref{I:green2} Since $g(\lambda,\cdot)=0$ on the interior of 
$K(\lambda)$, it is certainly harmonic there. On the exterior
of $K(\lambda)$, where it is strictly positive, it is the restriction
of a pluriharmonic function, so it is harmonic there as well.
This proves \eqref{I:green2}.

\eqref{I:green3}
Summing the inequalities \eqref{E:gineq}, we obtain
\[
0\le g(\lambda,z)-\log^+(|z|/R)\le\sum_{n\ge1}h_n(\lambda).
\]
This implies that $g(\lambda,z)-\log|z|$ is bounded on $|z|>R$. This proves \eqref{I:green3}.
\end{proof}

\begin{proof}[Completion of the proof of Theorem~\ref{T:lsc}]
By Lemma~\ref{L:capposzero}, either $c(J(\lambda))=0$
for all $\lambda\in\Lambda$ or $c(J(\lambda))>0$
for all $\lambda\in\Lambda$. 

In the first case, since $c(J(\lambda))=0$,
the set $J(\lambda)$ is totally disconnected and
polynomially convex for all $\lambda\in\Lambda$.
Thus $K(\lambda)=J(\lambda)$  and $K(\lambda)$
is totally disconnected for all $\lambda\in\Lambda$. 
Now, from Theorem~\ref{T:Kanal}, the multifunction $K$ is  analytic
on $\Lambda$, and so, using 
Theorem~\ref{T:totdisc},
we deduce that $K$ is continuous. In particular, $K$ is lower semicontinuous, 
and therefore so is $J$, since $J=K$.

Now suppose that we are in the second case, 
with $c(J(\lambda))>0$ for all $\lambda\in\Lambda$,
so Lemma~\ref{L:green} applies.
Let $\lambda_0\in\Lambda$ and let $V$ be an open
disk in~$\CC$ such that $J(\lambda_0)\cap V\ne\emptyset$.
We need to show that there exists an open neighbourhood $\Delta$
of $\lambda_0$ such that $J(\lambda)\cap V\ne\emptyset$
for all $\lambda\in \Delta$. Suppose, for a contradiction, that
no such $\Delta$ exists. 
Then there is a sequence $\lambda_j\to\lambda_0$ such that
$V\cap J(\lambda_j)=\emptyset$ for all $j\ge1$.
Let $g:\Lambda\times \CC\to[0,\infty)$ be the function
constructed in Lemma~\ref{L:green}.
 Then each function $g(\lambda_j,\cdot)$ is harmonic on $V$.
Continuity of $g$ implies that $g(\lambda_j,\cdot)\to g(\lambda_0,\cdot)$ locally uniformly on $V$, so 
$g(\lambda_0,\cdot)$ is harmonic on $V$.
It is non-negative and vanishes at each point of $V\cap J(\lambda_0)$.
The minimum principle therefore implies that it is identically zero on $V$.
But $J(\lambda_0)=\partial K(\lambda_0)$, so $V$ contains a point
outside $K(\lambda_0)$, where $g(\lambda_0,\cdot)$ is strictly positive.
This contradiction completes the proof of the theorem.
\end{proof}

%%%%%%%%%%%%%%%%%%%%%%%%%%%%%%%

\section{Analyticity of $J^*$: the proof of Theorem~\ref{T:anal}}\label{S:pfanal}

As in the previous section, $\Lambda$ denotes a plane domain,
$\{P_{n,\lambda}\}_{n\ge1,\lambda\in\Lambda}$
is an analytic family of polynomials satisfying 
\eqref{E:unif}, 
and  $J(\lambda)_{\lambda\in\Lambda}$ and $K(\lambda)_{\lambda\in\Lambda}$
are the associated families of Julia sets and filled-in Julia sets respectively.

The proof of Theorem~\ref{T:anal} hinges on
the following persistence lemma.

\begin{lemma}\label{L:persist}
Let $\Delta\subset\Lambda$ and $D\subset\CC$ be open disks
such that $D\cap J(\lambda)=\emptyset$ for all $\lambda\in \Delta$.
Then either $D\cap K(\lambda)=\emptyset$ for all $\lambda\in \Delta$
or $D\subset K(\lambda)$ for all $\lambda\in \Delta$.
\end{lemma}

\begin{proof}
If $c(J(\lambda))=0$ for all $\lambda\in\Lambda$,
then $J(\lambda)=K(\lambda)$ for all $\lambda\in\Lambda$,
and the result is obvious. So, using Lemma~\ref{L:capposzero},
we may as well suppose that $c(J(\lambda))>0$ for all
$\lambda\in\Lambda$, in which case there exists a function $g:\Lambda\times\CC\to[0,\infty)$
with the properties stated in Lemma~\ref{L:green}.

Let $\Delta\subset\Lambda$ and $D\subset\CC$ be open disks
such that $D\cap J(\lambda)=\emptyset$ for all $\lambda\in \Delta$.
For each $\lambda\in \Delta$,
as $J(\lambda)=\partial K(\lambda)$ and $D$ is connected,
either $D\subset K(\lambda)$ 
or $D\cap K(\lambda)=\emptyset$. Set
\[
\Gamma:=\{\lambda\in \Delta:D\subset K(\lambda)\}.
\]
Thus $g=0$ on $\Gamma\times D$ and $g>0$ on $(\Delta\setminus \Gamma)\times D$. 
In particular, as $g$ is continuous on $\Delta\times D$,
the set $\Gamma$ is closed in $\Delta$.
Our goal is to show that either $\Gamma=\Delta$ or $\Gamma=\emptyset$.

Suppose that $\Gamma\ne \Delta$. 
Fix $\lambda_1\in \Delta\setminus \Gamma$.
Then $D$ is a subset of $\CC\setminus K(\lambda_1)$, 
a connected set on which the harmonic function $g(\lambda_1,\cdot)$
is unbounded. It follows that $g(\lambda_1,\cdot)$ is non-constant
on $D$, so there exists $z_1\in D$ such that 
\begin{equation}\label{E:nonzero}
\frac{\partial g}{\partial z}(\lambda_1,z_1)\ne0.
\end{equation}
Define $f:\Delta\to\CC$ by
\[
f(\lambda):=\frac{\partial g}{\partial z}(\lambda,z_1)
\quad(\lambda\in \Delta).
\]
We claim that $f$ is holomorphic on $\Delta$.
This will be proved in several steps.

We first show that $f$ is continuous on $\Delta$.
To see this, note that, for each $\lambda\in \Delta$,
the function $g(\lambda,\cdot)$ is harmonic on $D$,
so it satisfies Poisson's formula on any closed disk 
$\overline{B}(z_1,r)\subset D$:
\[
g(\lambda,z)=\frac{1}{2\pi}\int_0^{2\pi}
\Re\Bigl(\frac{re^{it}+z-z_1}{re^{it}-z+z_1}\Bigr) g(\lambda,z_1+re^{it})\,dt \quad(z\in{B}(z_1,r),\,\lambda\in \Delta).
\]
Taking $\partial/\partial z$ of both sides, we obtain
\[
\frac{\partial g}{\partial z}(\lambda,z)=\frac{1}{2\pi}\int_0^{2\pi}
\frac{re^{it}}{(re^{it}-z+z_1)^2}g(\lambda,z_1+re^{it})\,dt \quad(z\in{B}(z_1,r),\,\lambda\in \Delta).
\]
In particular, setting $z=z_1$, we deduce that
\[
f(\lambda)=\frac{1}{2\pi}\int_0^{2\pi}
\frac{1}{re^{it}}g(\lambda,z_1+re^{it})\,dt 
\quad(\lambda\in \Delta).
\]
Since  $g$ is continuous on $\Delta\times \overline{B}(z_1,r)$,
it follows that $f$ is continuous on $\Delta$.

Next we show that $f$ is holomorphic on $\Delta\setminus \Gamma$.
For this, we remark that, since $g$ is pluriharmonic on $\{g>0\}$,
it is in particular pluriharmonic on 
$(\Delta\setminus \Gamma)\times D$,
so it is smooth there and its complex Hessian is identically zero
(see e.g.\ \cite[p.35]{Kl91}).
It follows that $f$ is smooth on $\Delta\setminus \Gamma$ and satisfies
\[
\frac{\partial f}{\partial \overline{\lambda}}(\lambda)
=\frac{\partial^2 g}{\partial\overline{\lambda}\partial z}(\lambda,z_1)
=0
\quad(\lambda\in \Delta\setminus \Gamma).
\]

Next, we note that $f=0$ on $\Gamma$. 
This is obvious, because $g\equiv 0$ on $\Gamma\times D$.

Putting together what we have proved in the last 
three paragraphs, we have shown that $f$ is a continuous
function on $\Delta$ 
that is holomorphic on $\Delta\setminus f^{-1}(\{0\})$.
By Rad\'o's theorem (see e.g.\ \cite[Theorem~3.6.5]{Ra95}),
it follows that $f$ is actually holomorphic on the whole of $\Delta$,
as claimed above.

Now $f\not\equiv0$ on $\Delta$ since $f(\lambda_1)\ne0$ by 
\eqref{E:nonzero}. Therefore the zeros of $f$ in $\Delta$ are isolated
points. Since $f$ vanishes on $\Gamma$, it follows that $\Gamma$
is a discrete subset of $\Delta$. 

The function $g(\cdot,z_1)$ is continuous on $\Delta$
and harmonic on $\Delta\setminus \Gamma$. 
As $\Gamma$ is discrete,
the singularities are removable, so $g(\cdot,z_1)$
is actually harmonic on all of $\Delta$. Further,
$g(\cdot,z_1)\ge0$ and $g(\lambda_1,z_1)>0$, 
so the minimum principle for harmonic functions implies
that $g(\cdot,z_1)>0$ throughout $\Delta$. 
Recalling that $g=0$ on $\Gamma\times D$, we finally deduce that
$\Gamma=\emptyset$, as desired.
\end{proof}

With this lemma established, we are now
in a position to prove the main result.

\begin{proof}[Completion of the proof of Theorem~\ref{T:anal}]
Fix 
\[
R\ge 1+\sup_{n,\lambda}(2+\|P_{n,\lambda}\|)/\lfloor P_{n,\lambda}\rfloor,
\]
and distinct points $a,b\in\CC$ with $|a|=|b|= R$.
As usual, we write $Q_{n,\lambda}:=P_{n,\lambda}\circ\cdots\circ P_{1,\lambda}$.
Note that, since $R$ is an escape radius for the family
$\{P_{n,\lambda}\}$, we have 
$Q_{n,\lambda}^{-1}(\overline{B}(0,R))\subset\overline{B}(0,R)$
for all $n,\lambda$,
and in particular $Q_{n,\lambda}^{-1}\{a,b\}\subset\overline{B}(0,R)$. Thus, by Proposition~\ref{P:amfconstructions}\,\eqref{I:implicit}, 
the multifunctions $\lambda\mapsto Q_{n,\lambda}^{-1}\{a,b\}$ 
are analytic on $\Lambda$ for all $n\ge1$.
For each $n\ge1$,  define $L_n:\Lambda\to\kappa(\CC)$ by
\[
L_n(\lambda):=\overline{\bigcup_{k\ge n}Q_{k,\lambda}^{-1}\{a,b\}}
\quad(\lambda\in\Lambda).
\]
By Theorem~\ref{T:uscreg}, the upper semicontinuous regularization 
$L_n^*$ of $L_n$ is an analytic multifunction on $\Lambda$, 
and $\partial L_n^*(\lambda)\subset L_n(\lambda)$
for all $\lambda\in\Lambda$ outside a Borel set  of logarithmic capacity zero.

We now prove parts \eqref{I:i}, \eqref{I:ii} and \eqref{I:iii} of the theorem.

\medskip
\eqref{I:i} We claim that 
\begin{equation}\label{E:J*=L}
J^*(\lambda)=\bigcap_{n\ge1}L_n^*(\lambda)
\quad(\lambda\in\Lambda).
\end{equation}
If so, then, since $(L_n^*)$ is a decreasing sequence
of analytic multifunctions on~$\Lambda$,
Proposition~\ref{P:amfconstructions}\,\eqref{I:intersection}
implies that $J^*$ is analytic on $\Lambda$, as required.

One inclusion  in \eqref{E:J*=L} is straightforward.
Indeed, by formula \eqref{E:charJ}, we have 
$J(\lambda)=\cap_{n\ge1}L_n(\lambda)$. 
In particular, $J(\lambda)\subset L_n(\lambda)$ for each $n\ge1$, 
whence $J^*(\lambda)\subset L_n^*(\lambda)$,
and so $J^*(\lambda)\subset\cap_{n\ge1}L_n^*(\lambda)$.

For the reverse inclusion, we argue as follows.
For each $n\ge1$, since 
$L_n(\lambda)\subset Q_{n,\lambda}^{-1}(\overline{B}(0,R))$
and $\lambda\mapsto Q_{n,\lambda}^{-1}(\overline{B}(0,R))$ is upper semicontinuous, we have
\[
L_n^*(\lambda)\subset Q_{n,\lambda}^{-1}(\overline{B}(0,R) )\quad(\lambda\in\Lambda),
\]
and so, by formula \eqref{E:charK},
\begin{equation}\label{E:LsubsetK}
\bigcap_{n\ge1}L_n^*(\lambda)\subset K(\lambda)
\quad(\lambda\in\Lambda).
\end{equation}
Now let $\lambda_0\in\Lambda$ and $z_0\notin J^*(\lambda_0)$.
By upper semicontinuity of $J^*$, there exist open disks
$\Delta$ and $D$ around $\lambda_0$ and $z_0$ respectively
such that $D\cap J(\lambda)=\emptyset$ for all $\lambda\in \Delta$.
By Lemma~\ref{L:persist}, either $D\cap K(\lambda)=\emptyset$
for all $\lambda\in \Delta$ or $D\subset K(\lambda)$ for all $\lambda\in \Delta$. 
In the first case, \eqref{E:LsubsetK} implies that
$z_0\notin\cap_{n\ge1}L_n^*(\lambda_0)$.
In the second case, we have $D\cap L_1(\lambda)=\emptyset$
for all $\lambda\in \Delta$, so $z_0\notin L_1^*(\lambda_0)$.
Either way, $z_0\notin\cap_{n\ge1}L_n^*(\lambda_0)$.
This proves the reverse inclusion in \eqref{E:J*=L}.

\begin{remark}
Upper semicontinuous regularization cannot in general be interchanged with a decreasing intersection,
which is why Lemma~\ref{L:persist} is invoked to prove
\eqref{E:J*=L}. 
\end{remark}

\medskip
\eqref{I:ii}
In this part, we use the fact, mentioned above, 
that $\partial L_n^*(\lambda)\subset L_n(\lambda)$ 
for all $\lambda$ outside
a Borel set $\Xi_n$ of  capacity zero. Let  $\Xi:=\cup_{n\ge1}\Xi_n$. Then $\Xi$ too has capacity zero.

Fix $\lambda_1\in\Lambda\setminus \Xi$.
We shall show that $\partial J^*(\lambda_1)\subset J(\lambda_1)$.
Let $z_1\notin J(\lambda_1)$. Choose an open disk $D$
around $z_1$ such that $\overline{D}\cap J(\lambda_1)=\emptyset$.
By \eqref{E:charJ}, we have $J(\lambda)=\cap_{n\ge1}L_n(\lambda)$
for all $\lambda\in\Lambda$. Thus, by compactness,
there exists $n_1$ such that 
$D\cap L_{n_1}(\lambda_1)=\emptyset$.
Since $\lambda_1$ was chosen to be outside $\Xi$,
we have $\partial L_n^*(\lambda_1)\subset L_n(\lambda_1)\subset L_{n_1}(\lambda_1)$
for all $n\ge n_1$. 
Therefore $D\cap \partial L_{n}^*(\lambda_1)=\emptyset$
for all $n\ge n_1$.
As $D$ is connected, it follows that 
either $D\subset L_n^*(\lambda_1)$ for all $n\ge n_1$ 
or $D\cap L_n^*(\lambda_1)=\emptyset$ for some $n\ge n_1$.
Using \eqref{E:J*=L}, we deduce that $D\subset J^*(\lambda_1)$
in the first case, and $D\cap J^*(\lambda_1)=\emptyset$ in the 
second. Either way, $z_1\notin\partial J^*(\lambda_1)$.

\medskip
\eqref{I:iii}
This part is a known consequence of the lower
semicontinuity of~$J$, proved in Theorem~\ref{T:lsc}.
We include a short proof for completeness.

Let $(V_j)$ be a countable base of open sets of $\CC$. For each $j$, define
\[
\Omega_j:=\{\lambda\in\Lambda:  J(\lambda)\cap V_j\ne\emptyset\}.
\]
Then $\Omega_j$ is open in $\Lambda$, since $J$ is lower semicontinuous.  By Baire's theorem, 
$\Lambda\setminus\cup_j\partial \Omega_j$ 
is a dense $G_\delta$-subset of $\Lambda$.
We shall show that $J^*(\lambda)=J(\lambda)$
for all $\lambda\in\Lambda\setminus\cup_j\partial \Omega_j$.

Suppose that $J^*(\lambda)\ne J(\lambda)$. 
Pick $z\in J^*(\lambda)\setminus J(\lambda)$. Since $z\notin J(\lambda)$, there exists
$V_j$ containing $z$ such that $V_j\cap J(\lambda)=\emptyset$,
so $\lambda\notin \Omega_j$.
And since $z\in J^*(\lambda)$, we have $\lambda\in \overline{\Omega}_j$.
Therefore $\lambda\in\partial \Omega_j$.
Consequently, $\lambda\notin\cup_j\partial \Omega_j$
implies that $J^*(\lambda)=J(\lambda)$, as desired.
\end{proof}

%%%%%%%%%%%%%%%%%%%%%%%%%%%%%%%

\section{Examples on the sharpness of Theorems~\ref{T:lsc} and \ref{T:anal}}\label{S:examples}

\subsection{Optimality of the conditions \eqref{E:unif}
in Theorems~\ref{T:lsc} and \ref{T:anal}}

In this subsection we present examples to show that,
if any one of the three conditions
in \eqref{E:unif} is omitted, then both Theorems~\ref{T:lsc} and
\ref{T:anal}  break down.

\begin{example}[Omission of  the condition $\min_{n,\lambda}\deg P_{n,\lambda}\ge2$]\label{X:degree}
We take $\Lambda=\DD$, the open unit disk. For $\lambda\in\Lambda$,
let $\{P_{n,\lambda}(z)\}$ be the sequence of polynomials
obtained by concatenating the blocks
\begin{equation}\label{E:block}
A_{1,\lambda},\ldots,A_{m,\lambda},
A_{m,\lambda}^{-1},\ldots,A_{1,\lambda}^{-1},
B_{1,\lambda},\ldots,B_{m,\lambda},
B_{m,\lambda}^{-1},\ldots,B_{1,\lambda}^{-1}
\end{equation}
for $m=1,2,3,\dots$, where
\[
A_{k,\lambda}(z):=\frac{k+1}{k}e^\lambda z
\quad\text{and}\quad
 B_{k,\lambda}(z):=2z-1.
\]
Evidently $\{P_{n,\lambda}\}$ is an analytic family.
Also we have $\lfloor P_{n,\lambda}\rfloor\ge 1/(2e)$
and $\|P_{n,\lambda}\|/\lfloor P_{n,\lambda}\rfloor\le 2$
for all $n,\lambda$, so the second and third conditions
in \eqref{E:unif} are satisfied, even though the first
condition is obviously violated.

Each complete block in \eqref{E:block}  composes to the identity. Thus, if  
$Q_{n,\lambda}:=P_{n,\lambda}\circ\cdots\circ P_{1,\lambda}$,
then  the set of functions $\{Q_{n,\lambda}(z):n\ge1\}$
is equal to
\[
\bigl\{(k+1)e^{k\lambda}z:k\ge0\bigr\}
\cup\bigl\{1+2^k(z-1):k\ge0\bigr\}.
\]
If $\Re\lambda<0$, then the coefficients $(k+1)e^{k\lambda}$ are
bounded (and tend to zero).
If $\Re\lambda\ge0$, then the moduli of the coefficients tend to infinity.
Therefore  the first family is a normal family on $\CC$ if $\Re\lambda<0$ 
and  its set of normality is $\CC\setminus\{0\}$ if $\Re\lambda\ge0$. 
The second family has as its set of normality $\CC\setminus\{1\}$ for every parameter $\lambda\in\DD$. 
Consequently,
\[
J(\lambda)=
\begin{cases}
\{1\},&\lambda\in\DD,~\Re\lambda<0,\\
\{0,1\},&\lambda\in\DD,~\Re\lambda\ge0.
\end{cases}
\]
Thus $J$ is not lower semicontinuous on $\DD$, showing that
Theorem~\ref{T:lsc} breaks down in this case.

Taking the upper semicontinuous regularization of $J$, we obtain
\[
J^*(\lambda)=
\begin{cases}
\{1\},&\lambda\in\DD,~\Re\lambda<0,\\
\{0,1\},&\lambda\in\DD,~\Re\lambda\ge0.
\end{cases}
\]
Indeed, $J^*=J$, because $J$ is already upper semicontinuous.
However,  $J^*$ is not analytic on $\DD$.
To see this, observe that, if $v:\DD\times\CC\to\RR$ is the 
plurisubharmonic function  $v(\lambda,z):=1-\Re z$ and
if $u:\DD\to\RR$ is defined by 
\[
u(\lambda):=\sup\{v(\lambda,z):z\in J^*(\lambda)\},
\]
then
\[
u(\lambda)=
\begin{cases}
0,&\lambda\in\DD,~\Re\lambda<0,\\
1,&\lambda\in\DD,~\Re\lambda\ge0,
\end{cases}
\]
which is not subharmonic on $\DD$, since it attains
a maximum on $\DD$ without being constant.
Thus Theorem~\ref{T:anal}  breaks down in this case.
\end{example}

\begin{example}[Omission of  the condition $\inf_{n,\lambda}\lfloor P_{n,\lambda}\rfloor>0$]\label{X:floor}
Let $\Lambda=\CC$. For $\lambda\in\Lambda$,
set
\[
P_{n,\lambda}(z):=
\exp\bigl((-1)^n(2n-1)2^n\lambda\bigr)z^2 \quad(n\ge1).
\]
Evidently $\{P_{n,\lambda}\}$ is an analytic family
and $\deg P_{n,\lambda}=2$ for all $n,\lambda$.
Also $\|P_{n,\lambda}\|=\lfloor P_{n,\lambda}\rfloor=
\exp\bigl((-1)^n(2n-1)2^n\Re\lambda\bigr)$, 
so $\|P_{n,\lambda}\|/\lfloor P_{n,\lambda}\rfloor=1$ 
for all $n,\lambda$.
Thus the first and third conditions of \eqref{E:unif} are
satisfied. On the other hand, the second condition is violated,
since $\liminf_{n\to\infty}\lfloor P_{n,\lambda}\rfloor=0$
for all $\lambda\in\CC$ with $\Re\lambda\ne0$.

Set $Q_{n,\lambda}:=P_{n,\lambda}\circ\cdots\circ P_{1,\lambda}$. 
A simple induction shows that
\begin{equation}\label{E:monomial-compositions}
Q_{n,\lambda}(z)=
\exp\!\bigl((-1)^n n2^n\lambda\bigr)z^{2^n}.
\end{equation}

If $\Re\lambda=0$, then
$|Q_{n,\lambda}(z)|=|z|^{2^n}$ for all $n$,
so the Julia set is the unit circle.
If $\Re\lambda\ne0$, 
then one of the two subsequences in \eqref{E:monomial-compositions}, 
corresponding to even and odd indices, 
tends locally uniformly to zero on the whole plane, 
while the other tends locally uniformly to infinity outside the origin.
The full family is therefore normal on
$\CC\setminus\{0\}$. It is not normal at $0$, because every iterate
vanishes there, whereas the expanding subsequence tends to infinity at
every nonzero point. We conclude that
\[
J(\lambda)=
\begin{cases}
\{|z|=1\},&\Re\lambda=0,\\
\{0\},&\Re\lambda\ne0.
\end{cases}
\]
Thus $J$ is not lower semicontinuous on $\CC$, showing that
Theorem~\ref{T:lsc} breaks down in this case.

Taking the upper semicontinuous regularization of $J$, we obtain
\[
J^*(\lambda)=
\begin{cases}
\{|z|=1\}\cup\{0\},&\Re\lambda=0,\\
\{0\},&\Re\lambda\ne0.
\end{cases}
\]
This multifunction is not analytic on $\CC$.
To see this, observe that $v(\lambda,z):=|z|$ is plurisubharmonic on $\CC\times\CC$, but
\[
u(\lambda):=\sup_{z\in J^*(\lambda)}v(\lambda,z)=
\begin{cases}
1,&\Re\lambda=0,\\
0,&\Re\lambda\ne0
\end{cases}
\]
 is not subharmonic on $\CC$, since it attains
a maximum on $\CC$ without being constant.
Thus Theorem~\ref{T:anal} breaks down in this case.
\end{example}

\begin{remark}
In Example~\ref{X:floor}, not only does Theorem~\ref{T:anal}\,\eqref{I:i} break down, 
but Theorem~\ref{T:anal}\,\eqref{I:ii} also fails to hold. 
Indeed, we have $0\in\partial J^*(\lambda)\setminus J(\lambda)$
for all $\lambda\in\CC$ with $\Re\lambda=0$, a set 
of positive capacity.
\end{remark}

\begin{example}[Omission of  the condition 
$\sup_{n,\lambda}\|P_{n,\lambda}\|/\lfloor P_{n,\lambda}\rfloor<\infty$]\label{X:norm}
Let $\Lambda=\CC$. For $\lambda\in\Lambda$,
set
\[
P_{n,\lambda}(z):=
\bigl(z-b_{n-1}(\lambda)\bigr)^2+b_n(\lambda),
\]
where $(b_n(\lambda))$ is the sequence defined  by
\[
b_0(\lambda):=0,
\qquad b_n(\lambda):=\lambda\,2^{2^n}\quad(n\ge1).
\]
Evidently $\{P_{n,\lambda}\}$ is an analytic family
and $\deg P_{n,\lambda}=2$ for all $n,\lambda$.
Also $\lfloor P_{n,\lambda}\rfloor=1$ for all $n,\lambda$.
Thus the first and second conditions of \eqref{E:unif} are
satisfied.
On the other hand, the third condition is violated,
since, if $\lambda\ne0$,
then for $n\ge2$
\[
\frac{\|P_{n,\lambda}\|}{\lfloor P_{n,\lambda}\rfloor}
=\|P_{n,\lambda}\|\ge 2|b_{n-1}(\lambda)|=2|\lambda|2^{2^{n-1}}
\longrightarrow\infty \quad(n\to\infty).
\]

Set $Q_{n,\lambda}:=P_{n,\lambda}\circ\cdots\circ P_{1,\lambda}$. 
The compositions telescope, giving
\[
Q_{n,\lambda}(z)=z^{2^n}+b_n(\lambda).
\]

At $\lambda=0$, this formula reduces to
$Q_{n,0}(z)=z^{2^n}$, so $J(0)=\{|z|=1\}$.

Now fix $\lambda\ne0$. On the disk $|z|<2$,
\[
Q_{n,\lambda}(z)
=2^{2^n}\bigl(\lambda+(z/2)^{2^n}\bigr)
\rightarrow\infty
\]
locally uniformly. Likewise, on the region $|z|>2$, 
\[
Q_{n,\lambda}(z)
=z^{2^n}\bigl(1+\lambda(2/z)^{2^n}\bigr)
\rightarrow\infty
\]
locally uniformly. Hence $J(\lambda)\subset \{|z|=2\}$.
If this inclusion were strict, then $\{Q_{n,\lambda}\}$
would be a normal family on a disk $D$ around 
some point of $|z|=2$, so some subsequence would converge spherically
there. The limit would equal~$\infty$ off $|z|=2$,
and therefore everywhere in $D$. This would contradict the fact
that the  zeros of $Q_{n,\lambda}$, which  have modulus
$2|\lambda|^{1/2^n}$ and arguments
equally spaced by $2\pi/2^n$, accumulate everywhere on $|z|=2$. Thus $J(\lambda)=\{|z|=2\}$.

We conclude that
\[
J(\lambda)=
\begin{cases}
\{|z|=1\},&\lambda=0,\\
\{|z|=2\},&\lambda\ne0.
\end{cases}
\]
Thus $J$ is not lower semicontinuous on $\CC$, showing that
Theorem~\ref{T:lsc} breaks down in this case.

Taking the upper semicontinuous regularization of $J$, we obtain
\[
J^*(\lambda)=
\begin{cases}
\{|z|=1\}\cup\{|z|=2\},&\lambda=0,\\
\{|z|=2\},&\lambda\ne0.
\end{cases}
\]
This multifunction is not analytic on $\CC$.
Indeed,   $v(\lambda,z):=-\log|z|$ is plurisubharmonic on $\CC\times(\CC\setminus\{0\})$, 
which contains the graph of $J^*$, but
\[
u(\lambda):=\sup_{z\in J^*(\lambda)}v(\lambda,z)=
\begin{cases}
0,&\lambda=0,\\
-\log 2,&\lambda\ne0,
\end{cases}
\]
which is not subharmonic on $\CC$, since it attains
a maximum on $\CC$ without being constant.
Thus Theorem~\ref{T:anal} breaks down in this case.
\end{example}

\subsection{Non-emptiness of the exceptional set}

Theorem~\ref{T:anal}\,\eqref{I:ii} affirms that, under the
conditions of the theorem, 
the inclusion $\partial J^*(\lambda)\subset J(\lambda)$ holds
for all $\lambda\in\Lambda$ outside an exceptional set of
logarithmic capacity zero. The following 
example shows that this exceptional set may
be non-empty. 

\begin{example}
Let $\Lambda:=\DD$. For $\lambda\in\Lambda$ and $n\ge1$, set
\[
P_{n,\lambda}(z):=z+\lambda(4z)^{n+1}+(4z^4)^{n+1}.
\]
Clearly $\{P_{n,\lambda}\}$ is an analytic family.
Also we have $\deg P_{n,\lambda}=4n+4\ge2$
and $\lfloor P_{n,\lambda}\rfloor=4^{n+1}$
and $\|P_{n,\lambda}\|=1+4^{n+1}(|\lambda|+1)$
for all $n,\lambda$,
so the conditions~\eqref{E:unif} are satisfied.

We claim that the filled-in Julia  sets $K(\lambda)$ associated with
$\{P_{n,\lambda}\}$ satisfy
\begin{align}
\label{E:K1} \overline{B}(0,1/3)&\subset K(0),\\ 
\label{E:K2} \overline{B}(0,1/16)&\subset K(\lambda) \quad(|\lambda|<1/16),\\ 
\label{E:K3} 1/4&\notin K(\lambda) \quad(0<\lambda<1).
\end{align}
Assuming this for the moment, we complete the example as follows.
For each $\lambda$ with $0<\lambda<1/16$,
we have $0\in K(\lambda)$ by \eqref{E:K2}, and $1/4\notin K(\lambda)$ by \eqref{E:K3},
so $[0,1/4]$ intersects $\partial K(\lambda)=J(\lambda)$.
For each $n\ge17$, pick $t_n\in [0,1/4]\cap J(1/n)$
and let $t$ be an accumulation point of the sequence 
$(t_n)$.
Then $t\in [0,1/4]\cap J^*(0)$.
Also, from \eqref{E:K2}, we have $0\notin J^*(0)$.
Therefore  $[0,1/4]\cap\partial J^*(0)\ne\emptyset$.
Finally, from \eqref{E:K1}, we have $[0,1/4]\cap J(0)=\emptyset$.
We conclude that $\partial J^*(0)\not\subset J(0)$, as required.

It remains to justify the claims \eqref{E:K1}--\eqref{E:K3}.
As usual, we define  $Q_{0,\lambda}(z):=z$
and $Q_{n,\lambda}:=P_{n,\lambda}\circ Q_{n-1,\lambda}$
for $n\ge1$.

We begin with \eqref{E:K1}. For $|w|\le 1/2$, we have
\[
|P_{n,0}(w)-w|=|(4w^4)^{n+1}|\le 1/4^{n+1}.
\]
Taking $w=Q_{n-1,0}(z)$, we deduce that,
if $|Q_{n-1,0}(z)|\le 1/2$, then
\[
|Q_{n,0}(z)|\le |Q_{n-1,0}(z)|+1/4^{n+1}.
\]
By induction, it follows that, if $|z|\le 1/3$, then
\[
|Q_{n,0}(z)|\le \frac{1}{3}+\sum_{k=1}^n\frac{1}{4^{k+1}}\le \frac{1}{2} \quad(n\ge0).
\]
Thus $\{|z|\le 1/3\}$ is disjoint from the attracting basin of infinity,
giving \eqref{E:K1}.

The proof of \eqref{E:K2} is quite similar. This time we begin
with the estimate \[
|P_{n,\lambda}(w)-w|\le \frac{1}{16}\Bigl(\frac{1}{2}\Bigr)^{n+1}+
\Bigl(\frac{1}{1024}\Bigr)^{n+1} 
\qquad(|\lambda|\le1/16,\,|w|\le 1/8).
\]
As in the proof of \eqref{E:K1}, it follows by induction that, if $|z|\le 1/16$, then
\[
|Q_{n,\lambda}(z)|\le \frac{1}{16}+ \sum_{k=1}^n\Bigl(\frac{1}{16}\Bigl(\frac{1}{2}\Bigr)^{k+1}+
\Bigl(\frac{1}{1024}\Bigr)^{k+1} \Bigr)\le \frac{1}{8}
\qquad(|\lambda|\le 1/16).
\]
It follows that the disk $\{|z|\le 1/16\}$ 
is disjoint from the attracting basin 
of infinity, which implies \eqref{E:K2}.

Finally, we turn to \eqref{E:K3}.
Fix $\lambda$ with $0<\lambda<1$, and set $x_n:=Q_{n,\lambda}(1/4)$. Then
\begin{equation}\label{E:recurrence}
x_0=1/4 
\quad\text{and}\quad
x_n= x_{n-1}+\lambda(4x_{n-1})^{n+1}+(4x_{n-1}^4)^{n+1}
\quad(n\ge1).
\end{equation}
In particular, we have $x_n\ge x_{n-1}$ for all $n\ge1$,
so $x_n\ge1/4$ for all $n\ge0$. Feeding this information
back into \eqref{E:recurrence}, we deduce that
$x_n\ge x_{n-1}+\lambda$ for all $n\ge1$,
whence $x_n\ge 1/4+n\lambda$ for all $n\ge0$.
In particular, $x_n\to\infty$. In other words, 
$Q_{n,\lambda}(1/4)\to\infty$
as $n\to\infty$. This implies \eqref{E:K3}.
\end{example}

%%%%%%%%%%%%%%%%%%%%%%%%%%%%%%
%%%%%%%%%%%%%%%%%%%%%%%%%%%%%%

\subsection*{Acknowledgement}
The authors are grateful to Mario Roy for valuable discussions
on the topic of this article.

\subsection*{AI tools declaration}
Part of this paper is based on Fortier's master's thesis
\cite{Fo10}, 
which was itself based on an unpublished note
written earlier by Baribeau, Ransford and Mario Roy. 
In preparing the present work, the authors used ChatGPT (both Sol and  Astra) 
to develop and explore strategies for proving the key result, Lemma~\ref{L:persist},
thereby enabling them  to complete the proof of Theorem~\ref{T:anal}. 
They also used ChatGPT to generate the examples
in~\S\ref{S:examples}.
The final mathematical  text was written entirely by the authors, 
who thoroughly corrected, verified, and streamlined the proposed arguments. 
The authors accept full responsibility for the accuracy and integrity 
of the final results presented in this paper.

\enlargethispage{\baselineskip}

\bibliographystyle{plain}
\bibliography{biblio}

\end{document}